\documentclass[11pt,reqno]{amsart}

\usepackage[
left=0.5in,
right=0.5in,
top=0.7in,
bottom=0.7in
]{geometry}

\usepackage{amsmath,amsthm,amssymb,amscd,amsfonts,mathrsfs,color}
\usepackage[mathscr]{eucal}
\usepackage{mathtools}
\usepackage{pgfplots}
\usepackage{placeins}
\mathtoolsset{showonlyrefs}
\usepgfplotslibrary{fillbetween}
\pgfplotsset{compat=1.18}
\usepackage[bookmarksnumbered,colorlinks,plainpages]{hyperref}

\newtheorem{theorem}{Theorem}[section]
\newtheorem{proposition}[theorem]{Proposition}
\newtheorem{lemma}[theorem]{Lemma}

\newtheorem{question}[theorem]{Question}
\theoremstyle{definition}
\newtheorem{definition}[theorem]{Definition}
\numberwithin{equation}{section}

\newcommand{\Mn}{\mathbb M_n}

\newcommand{\norm}[1]{\left\lVert #1\right\rVert}
\newcommand{\abs}[1]{\left\lvert #1\right\rvert}
\newcommand{\inner}[2]{\left\langle #1,#2\right\rangle}
\newcommand{\C}{\mathbb C}

\newcommand{\Tr}{\operatorname{Tr}}
\newcommand{\diag}{\operatorname{diag}}

\begin{document}

\title[Schatten norms of positive block matrices]
{Schatten norms of positive block matrices\\ with a normal off-diagonal block}
\author[M. R. Lahwate]{Mohamed Rassan Lahwate}

\address{Sciences and Technologies Team (ESTE),
			Higher School of Education and Training of El Jadida,
			Chouaib Doukkali University,
			El Jadida, Morocco.}
		\email{mohamedghassane94@gmail.com}


\begin{abstract}
Let $M=\begin{bmatrix}A&N\\N^*&B\end{bmatrix}$ be a positive semidefinite
block matrix whose off-diagonal block $N$ is normal. Bourin and Lee asked
for which $p\in[1,\infty]$ the inequality $\norm{M}_p\leq\norm{A+B}_p$
holds in every dimension. We prove that it holds for $1\leq p\leq3$. For
$1<p\leq3$, equality holds if and only if $AB=N^*N$, and the inequality
holds for all positive completions of a given block $N$ if and only if $N$
is normal.
\end{abstract}

	\maketitle

\section{Introduction and preliminaries}

This paper compares the Schatten norms of a positive semidefinite block matrix
with those of the sum of its diagonal blocks. Let
\begin{equation}\label{eq:M-general}
 M=\begin{bmatrix}A&X\\X^*&B\end{bmatrix}\geq0,
 \qquad
 A,B,X\in\Mn,
\end{equation}
where $\Mn$ is the space of $n\times n$ complex matrices, with identity
matrix $I=I_n$, and where $M\geq0$ means that $M$ is positive semidefinite.
The sum $A+B$ is called the partial trace of $M$, a notion that comes from
quantum information theory. For $1\leq p<\infty$, let
\[
 \norm{Z}_p=\bigl(\Tr\abs{Z}^p\bigr)^{1/p},
 \qquad
 \abs{Z}=(Z^*Z)^{1/2},
\]
be the Schatten $p$-norm, and let $\norm{Z}_\infty$ be the operator norm. The
trace is always applied to the whole product that follows it. For example,
$\Tr(A+B)^2$ means $\Tr\bigl((A+B)^2\bigr)$.

The norm of $M$ is always controlled by the norms of $A$ and $B$. Indeed, a
decomposition of $M$ due to Bourin and Lee,
see~\cite[Lemma~1.1]{BourinLeeLin}, and the triangle inequality give
\[
 \norm{M}_p\leq\norm{A}_p+\norm{B}_p .
\]
We are interested in the stronger inequality
\begin{equation}\label{eq:partial-trace-ineq}
 \norm{M}_p\leq\norm{A+B}_p .
\end{equation}

For $p=1$, both sides are equal to $\Tr(A+B)$. For $p>1$, the inequality is
false in general. The following example is taken
from~\cite[Example~2.9]{BourinLeeLin}. Let
\[
 A=\begin{bmatrix}1&0\\0&0\end{bmatrix},
 \qquad
 B=\begin{bmatrix}0&0\\0&1\end{bmatrix},
 \qquad
 X=\begin{bmatrix}0&1\\0&0\end{bmatrix}.
\]
Then the eigenvalues of $M$ are $2,0,0,0$, while $A+B=I$. Hence
\[
 \norm{M}_p=2>2^{1/p}=\norm{A+B}_p ,
\]
and a condition on the off-diagonal block $X$ is needed.

The simplest condition is that $X$ is Hermitian. In this case,
\eqref{eq:partial-trace-ineq} holds for every $1\leq p\leq\infty$, and even
for every unitarily invariant norm. This is a special case of a theorem of
Hiroshima~\cite{Hiroshima} on the eigenvalues of quantum states; see also Lin
and Wolkowicz~\cite{LinWolkowicz} and Bourin and
Lee~\cite[Corollary~1.3]{BourinLee2013}. Since Hermitian matrices are normal,
it is natural to ask whether the normality of $X$, that is,
\[
 X^*X=XX^*,
\]
is sufficient. Bourin et al.~\cite[Conjecture~2.14]{BourinLeeLin} conjectured
that it is.

The conjecture is true for a special class of normal matrices. This follows
from a general result of Bourin and Mhanna~\cite{BourinMhanna}: for every
block $X$,
\[
 \norm{M}_p\leq\norm{A+B+\omega I}_p,
 \qquad
 1\leq p\leq\infty,
\]
where $\omega$ is the width of the numerical range of $X$. In other words,
$\omega$ is the smallest width of a strip that contains the numbers
$\inner{Xv}{v}$ for all unit vectors $v$. This width is zero if and only if
\[
 X=\alpha H+\beta I,
 \qquad
 H=H^*,
 \qquad
 \alpha,\beta\in\C .
\]
Such a matrix $X$ is called essentially Hermitian, and
\eqref{eq:partial-trace-ineq} holds for it; see also
Mhanna~\cite[Theorem~2.6]{Mhanna}. Every normal matrix in $\mathbb M_2$ has
this form, so the conjecture is true for
$n=2$~\cite[Remark~2.7]{Mhanna}. For $n=3$, however, it is false. Gumus et al.~\cite[Example~2.1]{Gumus} gave an explicit example with a
unitary block $X\in\mathbb M_3$ and
\[
 \norm{M}_\infty>\norm{A+B}_\infty ;
\]
see also Hayashi~\cite[Section~2]{Hayashi}.

For $p=\infty$, the exact condition on $X$ is now known. Recently,
Sababheh~\cite[Theorem~5.2]{Sababheh} proved that
\[
 \norm{M}_\infty\leq\norm{A+B}_\infty
\]
holds for all $A,B\in\Mn$ with $M\geq0$ if and only if $X$ is essentially
Hermitian. Another proof is due to Colbrook~\cite[Theorem~1.1]{Colbrook}. For
the other normal matrices, an additional term is needed. If $X$ is normal and its
eigenvalues lie in a disk of radius $r$, then
\[
 \norm{M}_\infty\leq\norm{A+B}_\infty+r ,
\]
by a result of Bourin and Lee~\cite[Corollary~3.1]{BourinLee2022}. The
constant $r$ is best possible; see Aouichaoui and
Lee~\cite[Theorem~5.1]{AouichaouiLee} and
Sababheh~\cite[Theorem~6.2]{Sababheh}.

For $p=2$, the exact condition is weaker. Bourin and
Lee~\cite[Proposition~3.4]{BourinLee2022} showed that
\[
 \norm{M}_2\leq\norm{A+B}_2
\]
holds for all $A,B\in\Mn$ with $M\geq0$ if and only if $X$ is normal.

Thus normality is the right condition for $p=2$, but it is not sufficient
for $p=\infty$. This led Bourin and Lee~\cite[Section~3]{BourinLee2022} to
the following question.

\begin{question}\label{q:BL}
For which $p\in[1,\infty]$ does the inequality
\begin{equation}\label{eq:BL}
 \norm{\begin{bmatrix}A&N\\N^*&B\end{bmatrix}}_p\leq\norm{A+B}_p
\end{equation}
hold for every positive semidefinite block matrix with a normal off-diagonal
block $N$?
\end{question}

By the results above, the answer is positive for $p=1$ and $p=2$, and
negative for $p=\infty$. It is also negative for large $p$, since Gumus et
al. observed that~\eqref{eq:BL} fails in their example for every $p>25.14$.
We are not aware of any result for the other exponents.

In this paper, we prove that the answer is positive for every
$1\leq p\leq3$. For $1<p\leq3$, we also determine the case of equality: the
two sides of~\eqref{eq:BL} are equal if and only if
\[
 AB=N^*N .
\]
Moreover, normality is necessary for these exponents:
if~\eqref{eq:partial-trace-ineq} holds for all $A,B\in\Mn$ with $M\geq0$,
then $X$ is normal. The exponents $p>3$ are not considered here.

The method depends on the exponent. For $p=2$ and $p=3$, the powers of $M$
can be expanded, and the two sides of~\eqref{eq:BL} can be compared by exact
formulas. They lead, in Section~\ref{sec:integers}, to
\[
 \Tr(A+B)^2-\Tr M^2=2\Tr(AB-N^*N)\geq0
\]
and
\[
 \Tr(A+B)^3-\Tr M^3=3\Tr(A+B)(AB-N^*N)\geq0 .
\]
The matrix $AB-N^*N$ appears in both formulas, and this explains the
condition for equality.

Between the integers, the powers are no longer polynomials, and each
interval requires its own tool. For $1<p<2$, this tool is a determinant
inequality. In Section~\ref{sec:1-2}, we show that
\[
 \det\Bigl(I_{2n}+\frac Mt\Bigr)\geq\det\Bigl(I_n+\frac{A+B}t\Bigr),
 \qquad
 t>0,
\]
whenever the off-diagonal block of $M$ is normal. Then \eqref{eq:BL}
follows by integration with respect to $t$.

For $2<p<3$, determinants are replaced by traces. The key result of
Section~\ref{sec:2-3} is the inequality
\[
 \Tr g(Y)\,h\bigl(NY^{-1}N^*\bigr)
 \geq
 \Tr g(Y)\,h\bigl(Y^{-1/2}N^*NY^{-1/2}\bigr).
\]
Here $N$ is normal, $Y$ is positive definite, $g$ is nondecreasing, and
$h:[0,\infty)\to[0,\infty)$ is operator monotone; this notion is recalled in
the same section. Finally, the necessity of normality is proved in
Section~\ref{sec:normality}.

We now fix the notation and collect some facts for the next sections. For
Hermitian matrices $Y_1$ and $Y_2$, we write $Y_1\geq Y_2$ if
$Y_1-Y_2$ is positive semidefinite, and $Y_1>Y_2$ if $Y_1-Y_2$ is positive
definite. If $Y$ is Hermitian and $f$ is a real function defined on its
eigenvalues, then $f(Y)$ is the Hermitian matrix given by the spectral
theorem.

From now on, a normal off-diagonal block is denoted by $N$. It is convenient
to give a name to the corresponding block matrices.

\begin{definition}\label{def:admissible}
A matrix $M\in\mathbb M_{2n}$ is called \emph{admissible} if
\begin{equation}\label{eq:M}
 M=\begin{bmatrix}A&N\\N^*&B\end{bmatrix}\geq0,
 \qquad
 A,B,N\in\Mn,
 \qquad
 N^*N=NN^* .
\end{equation}
\end{definition}

With an admissible matrix $M$, we associate the two matrices
\[
 S=A+B
 \qquad\text{and}\qquad
 Q=N^*N=NN^* .
\]
The two sides of~\eqref{eq:BL} are then compared through the quantity
\[
 D_p=\Tr S^p-\Tr M^p,
 \qquad
 p\geq1 .
\]
Indeed, since $M\geq0$ and $S\geq0$, we have
\[
 D_p=\norm{S}_p^p-\norm{M}_p^p .
\]
Thus~\eqref{eq:BL} means that $D_p\geq0$, and Question~\ref{q:BL} becomes a
question about the sign of $D_p$. For $p=1$, this sign is known:
since $\Tr M=\Tr A+\Tr B=\Tr S$, we have $D_1=0$.

We close this section with three elementary lemmas. The first one describes
the possible blocks $B$ when $A$ and $X$ are given. It is based on the
following factorization. Let $P,R_1,R_2,W\in\Mn$, where $P$ is invertible.
Then
\begin{equation}\label{eq:schur}
 \begin{bmatrix}P&R_1\\R_2&W\end{bmatrix}
 =
 \begin{bmatrix}I&0\\R_2P^{-1}&I\end{bmatrix}
 \begin{bmatrix}P&0\\0&W-R_2P^{-1}R_1\end{bmatrix}
 \begin{bmatrix}I&P^{-1}R_1\\0&I\end{bmatrix}.
\end{equation}
The matrix $W-R_2P^{-1}R_1$ is called the Schur complement of the block $P$.
Taking determinants, we get
\begin{equation}\label{eq:schur-det}
 \det\begin{bmatrix}P&R_1\\R_2&W\end{bmatrix}
 =
 \det P\,\det\bigl(W-R_2P^{-1}R_1\bigr).
\end{equation}

\begin{lemma}\label{lem:positivity}
Let $A,B,X\in\Mn$, where $A>0$ and $B$ is Hermitian. Then
\[
 \begin{bmatrix}A&X\\X^*&B\end{bmatrix}\geq0
 \qquad\text{if and only if}\qquad
 B\geq X^*A^{-1}X .
\]
\end{lemma}

\begin{proof}
We apply~\eqref{eq:schur} with $P=A$, $R_1=X$, $R_2=X^*$ and $W=B$. The first
factor on the right side is invertible, and the last one is its adjoint.
Hence the block matrix is positive semidefinite if and only if the middle
factor is. Since $A>0$, this means that $B-X^*A^{-1}X\geq0$.
\end{proof}

In particular, if $A>0$ and a normal matrix $N$ are given, then the smallest
possible block $B$ is
\[
 B_0=N^*A^{-1}N .
\]
This smallest block will be the starting point of the proof in
Section~\ref{sec:1-2}.

Lemma~\ref{lem:positivity} requires $A>0$. The second lemma shows how to avoid
this restriction: we replace $M$ by $M+\varepsilon I_{2n}$, and we let
$\varepsilon\to0$ at the end. The same lemma allows us to rescale~$M$.

\begin{lemma}\label{lem:reductions}
Let $M$ be admissible, and let $S$ be the sum of its diagonal blocks.

\noindent{\rm (i)} For every $c>0$, the matrix $cM$ is admissible, and the
sum of its diagonal blocks is $cS$.

\noindent{\rm (ii)} For every $\varepsilon>0$, the matrix
$M+\varepsilon I_{2n}$ is admissible and positive definite, and the sum of
its diagonal blocks is $S+2\varepsilon I_n$.
\end{lemma}

\begin{proof}
We have
\[
 cM=\begin{bmatrix}cA&cN\\(cN)^*&cB\end{bmatrix}\geq0
 \qquad\text{and}\qquad
 M+\varepsilon I_{2n}
 =
 \begin{bmatrix}A+\varepsilon I&N\\N^*&B+\varepsilon I\end{bmatrix}
 \geq\varepsilon I_{2n}>0 .
\]
The off-diagonal blocks $cN$ and $N$ are normal. The sums of the diagonal
blocks are $cA+cB=cS$ and
$(A+\varepsilon I)+(B+\varepsilon I)=S+2\varepsilon I$.
\end{proof}

The last lemma explains the role of normality. It is Schur's
inequality~\cite[Section~2.5]{HornJohnson}: the eigenvalues of a matrix are
always controlled by its Schatten $2$-norm, and normal matrices are exactly
the matrices for which equality holds.

\begin{lemma}\label{lem:weyl}
Let $Z\in\mathbb M_m$ have eigenvalues $\mu_1,\dots,\mu_m$. Then
\[
 \sum_{i=1}^m\abs{\mu_i}^2\leq\norm{Z}_2^2,
\]
with equality if and only if $Z$ is normal.
\end{lemma}

\begin{proof}
By the Schur triangularization theorem, there are a unitary matrix $V$ and
an upper triangular matrix $T=(t_{ij})$ such that
\[
 Z=VTV^*
 \qquad\text{and}\qquad
 t_{ii}=\mu_i,
 \qquad
 1\leq i\leq m .
\]
Hence
\[
 \norm{Z}_2^2=\norm{T}_2^2
 =
 \sum_{i=1}^m\abs{\mu_i}^2+\sum_{i<j}\abs{t_{ij}}^2 .
\]
This proves the inequality. If equality holds, then $T$ is diagonal, and
$Z=VTV^*$ is normal. Conversely, if $Z$ is normal, then
$Z=V\operatorname{diag}(\mu_1,\dots,\mu_m)V^*$ for some unitary matrix $V$,
and equality holds.
\end{proof}

\section{\texorpdfstring{The exponents $p=2$ and $p=3$}{The exponents p = 2 and p = 3}}
\label{sec:integers}

We have seen that $D_1=0$. We now consider the next integer exponents, $p=2$
and $p=3$. Since $x^2$ and $x^3$ are polynomials, $D_2$ and $D_3$ can be
computed explicitly. The inequality $D_2\geq0$ is due to Bourin and
Lee~\cite[Proposition~3.4]{BourinLee2022}. We shall also determine when
equality holds, and for this purpose it is convenient to treat the two
exponents together.

Let $M$ be admissible. Since $M$ and $S$ do not have the same size, we
replace $S$ by the block diagonal matrix
\[
 \widehat S=S\oplus S=\begin{bmatrix}S&0\\0&S\end{bmatrix}.
\]
The difference between this matrix and $M$ is
\[
 H=\widehat S-M=\begin{bmatrix}B&-N\\-N^*&A\end{bmatrix}.
\]
The diagonal blocks of $M$ are $A$ and $B$, and $A+B=S$. Hence
\begin{equation}\label{eq:MS}
 \Tr M\widehat S=\Tr AS+\Tr BS=\Tr S^2
 \qquad\text{and}\qquad
 \Tr M\widehat S^{\,2}=\Tr AS^2+\Tr BS^2=\Tr S^3 .
\end{equation}
Since $\widehat S=M+H$, these identities express $D_2$ and $D_3$ by means of
$M$ and $H$. The main role will be played by the product
\begin{equation}\label{eq:MH}
 MH
 =
 \begin{bmatrix}A&N\\N^*&B\end{bmatrix}
 \begin{bmatrix}B&-N\\-N^*&A\end{bmatrix}
 =
 \begin{bmatrix}AB-Q&NA-AN\\N^*B-BN^*&BA-Q\end{bmatrix}.
\end{equation}

\begin{lemma}\label{lem:D23}
For every admissible matrix $M$,
\begin{equation}\label{eq:D2}
 D_2=2\Tr(AB-Q)=\Tr MH
\end{equation}
and
\begin{equation}\label{eq:D3}
 D_3=3\Tr S(AB-Q)=3\Tr M^2H=3\norm{M^{1/2}H}_2^2 .
\end{equation}
\end{lemma}

\begin{proof}
By~\eqref{eq:MS} and~\eqref{eq:MH},
\[
 D_2=\Tr M\widehat S-\Tr M^2=\Tr MH=\Tr(AB-Q)+\Tr(BA-Q)=2\Tr(AB-Q).
\]
This is~\eqref{eq:D2}.

For $p=3$, we write $\widehat S=M+H$ in the second identity
of~\eqref{eq:MS}. This gives
\[
 \Tr S^3=\Tr M(M+H)^2=\Tr M^3+2\Tr M^2H+\Tr MH^2,
\]
and therefore
\begin{equation}\label{eq:D3-sum}
 D_3=2\Tr M^2H+\Tr MH^2 .
\end{equation}
Both traces can be computed with the blocks of $MH$. Indeed,
$\Tr M^2H=\Tr M(MH)$ and $\Tr MH^2=\Tr H(MH)$. By~\eqref{eq:MH}, we get
\[
 \Tr M^2H
 =
 \Tr A(AB-Q)+\Tr N(N^*B-BN^*)+\Tr N^*(NA-AN)+\Tr B(BA-Q)
\]
and
\[
 \Tr MH^2
 =
 \Tr B(AB-Q)-\Tr N(N^*B-BN^*)-\Tr N^*(NA-AN)+\Tr A(BA-Q).
\]
The two terms in the middle vanish, because $N$ is normal:
\[
 \Tr N(N^*B-BN^*)=\Tr(NN^*-N^*N)B=0
 \qquad\text{and}\qquad
 \Tr N^*(NA-AN)=\Tr(N^*N-NN^*)A=0 .
\]
The sum of the two other terms is the same in both formulas, namely
\[
 \Tr A^2B+\Tr AB^2-\Tr AQ-\Tr BQ=\Tr S(AB-Q).
\]
Hence
\[
 \Tr M^2H=\Tr MH^2=\Tr S(AB-Q),
\]
and~\eqref{eq:D3-sum} becomes
\[
 D_3=3\Tr S(AB-Q)=3\Tr M^2H=3\Tr MH^2 .
\]
Finally, since $H$ is Hermitian,
\[
 \Tr MH^2=\Tr HMH=\norm{M^{1/2}H}_2^2 .
\]
This proves~\eqref{eq:D3}.
\end{proof}

The sign of $D_3$ is now visible. Formula~\eqref{eq:D3} shows that
$D_3\geq0$, and that $D_3=0$ if and only if
\[
 M^{1/2}H=0 .
\]
The sign of $D_2=\Tr MH$ is less clear. To find it, we shall use
Lemma~\ref{lem:weyl}. We shall also see that the equation $M^{1/2}H=0$
describes the case of equality for both exponents.

\begin{proposition}\label{prop:equality}
Let $M$ be admissible. Then $D_2\geq0$. Moreover, the following conditions
are equivalent:
\begin{enumerate}
\item[\rm (i)] $D_2=0$;
\item[\rm (ii)] $D_3=0$;
\item[\rm (iii)] $AB=Q$;
\item[\rm (iv)] there is a unitary matrix $U\in\Mn$ such that
\[
 U^*AU=\operatorname{diag}(a_i),
 \qquad
 U^*BU=\operatorname{diag}(b_i),
 \qquad
 U^*NU=\operatorname{diag}(\nu_i),
\]
where $a_ib_i=\abs{\nu_i}^2$ for $1\leq i\leq n$;
\item[\rm (v)] $M$ and $S$ have the same positive eigenvalues, counted
with multiplicity.
\end{enumerate}
\end{proposition}

\begin{proof}
We first prove that $D_2\geq0$. As in~\cite{BourinLee2022}, we factorize $N$,
and we compare it with the product of its factors in the opposite order. Let
us write
\[
 M^{1/2}=\begin{bmatrix}\Gamma_1&\Gamma_2\end{bmatrix},
\]
where $\Gamma_1$ and $\Gamma_2$ are matrices of size $2n\times n$. Since
$M=(M^{1/2})^*M^{1/2}$, we have
\[
 \begin{bmatrix}A&N\\N^*&B\end{bmatrix}
 =
 \begin{bmatrix}\Gamma_1^*\\\Gamma_2^*\end{bmatrix}
 \begin{bmatrix}\Gamma_1&\Gamma_2\end{bmatrix}
 =
 \begin{bmatrix}
  \Gamma_1^*\Gamma_1&\Gamma_1^*\Gamma_2\\
  \Gamma_2^*\Gamma_1&\Gamma_2^*\Gamma_2
 \end{bmatrix},
\]
and therefore
\begin{equation}\label{eq:Gram}
 A=\Gamma_1^*\Gamma_1,
 \qquad
 B=\Gamma_2^*\Gamma_2,
 \qquad
 N=\Gamma_1^*\Gamma_2 .
\end{equation}
The product in the opposite order is
\[
 L=\Gamma_2\Gamma_1^*\in\mathbb M_{2n}.
\]
We recall that $\norm{X}_2^2=\Tr X^*X=\Tr XX^*$ for every matrix $X$, square
or rectangular. By~\eqref{eq:Gram},
\[
 \norm{L}_2^2
 =
 \Tr\Gamma_1\Gamma_2^*\Gamma_2\Gamma_1^*
 =
 \Tr\Gamma_1B\Gamma_1^*
 =
 \Tr AB .
\]
Since $\norm{N}_2^2=\Tr Q$, formula~\eqref{eq:D2} becomes
\begin{equation}\label{eq:D2-L}
 D_2=2\bigl(\norm{L}_2^2-\norm{N}_2^2\bigr).
\end{equation}
Thus $D_2$ compares the norms of $L$ and $N$. We now compare their
eigenvalues. Let $\lambda\neq0$. By Sylvester's identity
$\det(I_{2n}-XY)=\det(I_n-YX)$, we have
\[
 \det(\lambda I_{2n}-L)
 =
 \lambda^{2n}\det\bigl(I_{2n}-\lambda^{-1}\Gamma_2\Gamma_1^*\bigr)
 =
 \lambda^{2n}\det\bigl(I_n-\lambda^{-1}\Gamma_1^*\Gamma_2\bigr)
 =
 \lambda^n\det(\lambda I_n-N).
\]
Both ends are polynomials in $\lambda$, so they are equal for every
$\lambda\in\C$. Hence, if $\mu_1,\dots,\mu_n$ are the eigenvalues of $N$,
then the eigenvalues of $L$ are $\mu_1,\dots,\mu_n$ and $n$ zeros. Since $N$
is normal, Lemma~\ref{lem:weyl} yields
\begin{equation}\label{eq:L-N}
 \norm{L}_2^2\geq\sum_{i=1}^n\abs{\mu_i}^2=\norm{N}_2^2 .
\end{equation}
By~\eqref{eq:D2-L}, this means that $D_2\geq0$.

(i)$\Rightarrow$(ii). Suppose that $D_2=0$. Then equality holds
in~\eqref{eq:L-N}, and Lemma~\ref{lem:weyl} shows that $L$ is normal. Hence,
for every matrix $X$ with $2n$ rows,
\[
 \norm{LX}_2^2=\Tr X^*L^*LX=\Tr X^*LL^*X=\norm{L^*X}_2^2 .
\]
We apply this to $X=\Gamma_1$ and to $X=\Gamma_2$. By~\eqref{eq:Gram},
\[
 L\Gamma_1=\Gamma_2A,
 \qquad
 L^*\Gamma_1=\Gamma_1N^*,
 \qquad
 L^*\Gamma_2=\Gamma_1B,
 \qquad
 L\Gamma_2=\Gamma_2N .
\]
Therefore
\[
 \Tr ABA=\norm{\Gamma_2A}_2^2=\norm{\Gamma_1N^*}_2^2=\Tr NAN^*=\Tr AQ
\]
and
\[
 \Tr BAB=\norm{\Gamma_1B}_2^2=\norm{\Gamma_2N}_2^2=\Tr N^*BN=\Tr BQ .
\]
The sum of these identities is $\Tr SAB=\Tr SQ$. By~\eqref{eq:D3}, this means
that $D_3=0$.

(ii)$\Rightarrow$(iii). If $D_3=0$, then $M^{1/2}H=0$ by~\eqref{eq:D3}, and
hence
\[
 MH=M^{1/2}\bigl(M^{1/2}H\bigr)=0 .
\]
The first diagonal block in~\eqref{eq:MH} gives $AB=Q$.

(iii)$\Rightarrow$(iv). Suppose that $AB=Q$. Then $D_3=0$ by~\eqref{eq:D3},
and we have just seen that $MH=0$. By~\eqref{eq:MH},
\[
 NA=AN,
 \qquad
 N^*B=BN^*,
 \qquad
 BA=Q=AB .
\]
Taking adjoints in the second identity, we also get $BN=NB$. Therefore
the normal matrices $A$, $B$ and $N$ commute, and they are diagonal in a
common orthonormal basis~\cite[Section~2.5]{HornJohnson}. In this basis, the
identity $AB=N^*N$ reads $a_ib_i=\abs{\nu_i}^2$ for every $i$.

(iv)$\Rightarrow$(v). We have
\[
 (U\oplus U)^*M(U\oplus U)
 =
 \begin{bmatrix}
  \operatorname{diag}(a_i)&\operatorname{diag}(\nu_i)\\
  \operatorname{diag}(\overline{\nu_i})&\operatorname{diag}(b_i)
 \end{bmatrix}.
\]
After a permutation of the coordinates, this matrix is the direct sum of the
$n$ matrices
\[
 \begin{bmatrix}a_i&\nu_i\\\overline{\nu_i}&b_i\end{bmatrix},
 \qquad
 1\leq i\leq n .
\]
The trace of the $i$-th matrix is $a_i+b_i$, and its determinant is
$a_ib_i-\abs{\nu_i}^2=0$. Hence its eigenvalues are $a_i+b_i$ and $0$. On
the other hand, the eigenvalues of $S=A+B$ are $a_1+b_1,\dots,a_n+b_n$. This
is~(v).

(v)$\Rightarrow$(i). The numbers $\Tr M^2$ and $\Tr S^2$ are the sums of the
squares of the eigenvalues of $M$ and of $S$. Hence $\Tr M^2=\Tr S^2$, that
is, $D_2=0$.
\end{proof}

Condition (v) does not involve the exponent. Hence, if $AB=Q$, then
\begin{equation}\label{eq:all-p}
 D_p=0
 \qquad
 \text{for every } p\geq1 .
\end{equation}
This settles one half of the equality case for every exponent. We now
conclude for $p=2$ and $p=3$.

\begin{theorem}\label{thm:integers}
Let $M$ be admissible, and let $p\in\{2,3\}$. Then
\[
 \norm{M}_p\leq\norm{A+B}_p .
\]
Equality holds if and only if $AB=Q$.
\end{theorem}

\begin{proof}
Recall that $D_p=\norm{A+B}_p^p-\norm{M}_p^p$. We have $D_2\geq0$ by
Proposition~\ref{prop:equality}, and $D_3\geq0$ by~\eqref{eq:D3}. The case of
equality is the equivalence of (i), (ii) and (iii) in
Proposition~\ref{prop:equality}.
\end{proof}

\section{\texorpdfstring{The range $1<p<2$}{The range 1 < p < 2}}
\label{sec:1-2}

We now pass to the exponents between the integers, and we start with
$1<p<2$. In this range, $x^p$ is not a polynomial, and $D_p$ cannot be
computed by an expansion as in Section~\ref{sec:integers}. Instead, we shall
write $x^p$ as an integral, over $t>0$, of the functions
\[
 \frac xt-\log\Bigl(1+\frac xt\Bigr).
\]
The terms $x/t$ do not contribute to $D_p$, because $\Tr M=\Tr S$. The
logarithms lead to determinants. Indeed, if $\lambda_1,\dots,\lambda_{2n}$
are the eigenvalues of $M$, then
\begin{equation}\label{eq:logdet}
 \sum_{j=1}^{2n}\log\Bigl(1+\frac{\lambda_j}t\Bigr)
 =
 \log\det\Bigl(I_{2n}+\frac Mt\Bigr),
\end{equation}
and a similar formula holds for the $n$ eigenvalues of $S$. Our strategy is
therefore to compare the determinants
of $I_{2n}+M/t$ and $I_n+S/t$ for every $t>0$, and then to integrate with
respect to $t$.

\subsection*{The determinant inequality}

The first step of this strategy is the main result of the section.

\begin{theorem}\label{thm:det}
Let $M$ be admissible. Then
\[
 \det\Bigl(I_{2n}+\frac Mt\Bigr)\geq\det\Bigl(I_n+\frac St\Bigr),
 \qquad
 t>0 .
\]
\end{theorem}

For a Hermitian block $N$, the inequality is due to Bourin et
al.~\cite[Corollary~2.3]{BourinLeeLin2013}. In this case, the eigenvalues of
$M$ are majorized by those of $S\oplus0$ (see also Lin and
Wolkowicz~\cite{LinWolkowicz}), and the function $\log(1+x)$ is concave. For
a normal block, this majorization is false in general, since it would
imply~\eqref{eq:BL} for $p=\infty$.

Lin~\cite[Proposition~2.3]{Lin2016} proved the inequality for the matrices
which remain positive semidefinite when $N$ and $N^*$ are interchanged. An
admissible matrix does not always have this property. An example is given by a
cyclic permutation matrix $N$ and
\[
 A=\diag(1,2,3),
 \qquad
 B=N^*A^{-1}N .
\]
We therefore need another argument.

By Lemma~\ref{lem:reductions}(i), the matrix $M/t$ is admissible, and the sum
of its diagonal blocks is $S/t$. Hence it suffices to take $t=1$. We first
study the smallest block
\[
 B_0=N^*A^{-1}N,
 \qquad
 A>0 .
\]
The corresponding matrix can be factorized as
\[
 M_0
 =
 \begin{bmatrix}A&N\\N^*&N^*A^{-1}N\end{bmatrix}
 =
 C^*C,
 \qquad
 C=\begin{bmatrix}A^{1/2}&A^{-1/2}N\end{bmatrix}.
\]
Since $NN^*=Q$, we have
\[
 I_n+CC^*
 =
 I+A+A^{-1/2}QA^{-1/2}
 =
 A^{-1/2}(A^2+A+Q)A^{-1/2}.
\]
Sylvester's identity $\det(I_{2n}+C^*C)=\det(I_n+CC^*)$ then gives
\begin{equation}\label{eq:det-M0}
 \det(I_{2n}+M_0)
 =
 \frac{\det(A^2+A+Q)}{\det A}.
\end{equation}
The sum of the diagonal blocks of $M_0$ is $A+N^*A^{-1}N$. Thus, for the
matrix $M_0$ and $t=1$, Theorem~\ref{thm:det} is equivalent to the following
inequality, which involves only $A$ and $N$.

\begin{lemma}\label{lem:det-smallest}
Let $A>0$, let $N$ be normal, and let $Q=N^*N$. Then
\[
 \det(A^2+A+Q)\geq\det A\,\det\bigl(I+A+N^*A^{-1}N\bigr).
\]
\end{lemma}

\begin{proof}
If $A$ is a scalar matrix, then both sides are equal. The idea of the proof
is to deform $A$ into a scalar matrix by raising its smallest eigenvalues,
and to follow the quotient of the two sides during this deformation.

For $Y>0$, define
\[
 \Phi(Y)=\log\det(Y^2+Y+Q)-\log\det Y-\log\det\bigl(I+Y+N^*Y^{-1}N\bigr).
\]
We have to show that $\Phi(A)\geq0$.

\emph{Step 1: scalar matrices.} Let $Y=\alpha I$ with $\alpha>0$. Then
\[
 I+Y+N^*Y^{-1}N=(1+\alpha)I+\alpha^{-1}Q
\]
and
\[
 Y^2+Y+Q=\alpha\bigl((1+\alpha)I+\alpha^{-1}Q\bigr).
\]
Since $\det Y=\alpha^n$, we get
\[
 \det(Y^2+Y+Q)
 =
 \alpha^n\det\bigl((1+\alpha)I+\alpha^{-1}Q\bigr)
 =
 \det Y\,\det\bigl(I+Y+N^*Y^{-1}N\bigr).
\]
In other words,
\begin{equation}\label{eq:scalar}
 \Phi(\alpha I)=0 .
\end{equation}

\emph{Step 2: the deformation.} Consider the spectral decomposition
\[
 A=\sum_{j=1}^m\alpha_jP_j,
 \qquad
 0<\alpha_1<\cdots<\alpha_m,
\]
where $P_1,\dots,P_m$ are orthogonal projections, $P_jP_k=0$ for $j\neq k$,
and $P_1+\cdots+P_m=I$. If $m=1$, then $A=\alpha_1I$, and the claim
is~\eqref{eq:scalar}. Suppose now that $m\geq2$. For
$\alpha_1\leq s\leq\alpha_m$, let
\[
 A_s=\sum_{j=1}^m\max\{\alpha_j,s\}\,P_j .
\]
Thus every eigenvalue of $A$ smaller than $s$ is replaced by $s$. The matrix
$A_s$ depends continuously on $s$, and
\[
 A_{\alpha_1}=A,
 \qquad
 A_{\alpha_m}=\alpha_mI,
 \qquad
 A_s\geq sI .
\]
We claim that
\begin{equation}\label{eq:Phi-decreasing}
 \frac{d}{ds}\Phi(A_s)\leq0,
 \qquad
 \alpha_i<s<\alpha_{i+1},
 \qquad
 1\leq i\leq m-1 .
\end{equation}
Suppose for a moment that this is true. Then the continuous function
$s\mapsto\Phi(A_s)$ is nonincreasing on each interval
$[\alpha_i,\alpha_{i+1}]$, and hence on $[\alpha_1,\alpha_m]$. Together
with~\eqref{eq:scalar}, this yields
\[
 \Phi(A)=\Phi(A_{\alpha_1})\geq\Phi(A_{\alpha_m})=\Phi(\alpha_mI)=0,
\]
which is the desired inequality. It remains to
prove~\eqref{eq:Phi-decreasing}.

\emph{Step 3: the derivative.} Let $\alpha_i<s<\alpha_{i+1}$, and put
$\Pi=P_1+\cdots+P_i$. Then
\[
 A_s=s\,\Pi+\sum_{j>i}\alpha_jP_j
 \qquad\text{and}\qquad
 A_s^2=s^2\,\Pi+\sum_{j>i}\alpha_j^2P_j .
\]
The projection $\Pi$ does not depend on $s$ in this interval. Therefore
\begin{equation}\label{eq:dA}
 \frac{d}{ds}A_s=\Pi
 \qquad\text{and}\qquad
 \frac{d}{ds}\bigl(A_s^2+A_s+Q\bigr)=(2s+1)\,\Pi .
\end{equation}
The last two terms of $\Phi(A_s)$ can be written as one determinant. For this
purpose, consider the block matrix
\[
 T_s=\begin{bmatrix}A_s&N\\-N^*&I+A_s\end{bmatrix}
\]
and the matrices
\[
 Y_0=A_s^2+A_s+Q,
 \qquad
 Y_1=I+A_s+N^*A_s^{-1}N,
 \qquad
 Y_2=A_s+N(I+A_s)^{-1}N^* .
\]
The Schur complement of the block $A_s$ in $T_s$ is $Y_1$. Hence
$\det T_s=\det A_s\,\det Y_1>0$ by~\eqref{eq:schur-det}, and
\[
 \Phi(A_s)=\log\det Y_0-\log\det T_s .
\]
The Schur complement of the block $I+A_s$ is $Y_2$, and it appears in the
inverse of $T_s$. More precisely,
\begin{equation}\label{eq:T-inverse}
 T_s^{-1}
 =
 \begin{bmatrix}
  Y_2^{-1}&-A_s^{-1}NY_1^{-1}\\
  (I+A_s)^{-1}N^*Y_2^{-1}&Y_1^{-1}
 \end{bmatrix}.
\end{equation}
Indeed, if we multiply $T_s$ by the two columns of this matrix, we find
\[
 \begin{bmatrix}
  \bigl(A_s+N(I+A_s)^{-1}N^*\bigr)Y_2^{-1}\\
  (-N^*+N^*)Y_2^{-1}
 \end{bmatrix}
 =
 \begin{bmatrix}I\\0\end{bmatrix}
 \qquad\text{and}\qquad
 \begin{bmatrix}
  (-N+N)Y_1^{-1}\\
  \bigl(N^*A_s^{-1}N+I+A_s\bigr)Y_1^{-1}
 \end{bmatrix}
 =
 \begin{bmatrix}0\\I\end{bmatrix}.
\]

We can now differentiate $\Phi(A_s)$. For a differentiable family of matrices
$Y$ with $\det Y>0$, Jacobi's formula is
\[
 \frac{d}{ds}\log\det Y=\Tr Y^{-1}\frac{dY}{ds}.
\]
By~\eqref{eq:dA} and~\eqref{eq:T-inverse}, we obtain
\[
 \frac{d}{ds}\log\det Y_0=(2s+1)\Tr Y_0^{-1}\Pi
\]
and
\[
 \frac{d}{ds}\log\det T_s
 =
 \Tr T_s^{-1}\begin{bmatrix}\Pi&0\\0&\Pi\end{bmatrix}
 =
 \Tr Y_2^{-1}\Pi+\Tr Y_1^{-1}\Pi .
\]
Consequently,
\begin{equation}\label{eq:Phi-derivative}
 \frac{d}{ds}\Phi(A_s)
 =
 (2s+1)\Tr Y_0^{-1}\Pi-\Tr Y_1^{-1}\Pi-\Tr Y_2^{-1}\Pi .
\end{equation}

\emph{Step 4: the sign of the derivative.} We compare $Y_1$ and $Y_2$ with
$Y_0$. If we write $Q=N^*N$ in $Y_0$, we find
\[
 Y_0-sY_1=(A_s-sI)(I+A_s)+N^*(A_s-sI)A_s^{-1}N .
\]
With $Q=NN^*$ instead, we get
\[
 Y_0-(s+1)Y_2=(A_s-sI)A_s+N(A_s-sI)(I+A_s)^{-1}N^* .
\]
This is where the normality of $N$ is used. Since $A_s\geq sI$, the right
sides are positive semidefinite, and thus
\[
 Y_0\geq sY_1
 \qquad\text{and}\qquad
 Y_0\geq(s+1)Y_2 .
\]
We now recall an elementary fact. Let $X\geq Y>0$. Then
$Y^{-1/2}XY^{-1/2}\geq I$, and hence
\[
 Y^{1/2}X^{-1}Y^{1/2}=\bigl(Y^{-1/2}XY^{-1/2}\bigr)^{-1}\leq I
 \qquad\text{and}\qquad
 \frac{\det X}{\det Y}=\det\bigl(Y^{-1/2}XY^{-1/2}\bigr)\geq1 .
\]
This means that
\begin{equation}\label{eq:order}
 X^{-1}\leq Y^{-1}
 \qquad\text{and}\qquad
 \det X\geq\det Y .
\end{equation}
In our case, the first inequality gives
\[
 Y_1^{-1}\geq s\,Y_0^{-1}
 \qquad\text{and}\qquad
 Y_2^{-1}\geq(s+1)\,Y_0^{-1}.
\]
Since $\Pi\geq0$, it follows that
\[
 \Tr Y_1^{-1}\Pi\geq s\Tr Y_0^{-1}\Pi
 \qquad\text{and}\qquad
 \Tr Y_2^{-1}\Pi\geq(s+1)\Tr Y_0^{-1}\Pi .
\]
We insert these estimates into~\eqref{eq:Phi-derivative}, and we conclude
that
\[
 \frac{d}{ds}\Phi(A_s)
 \leq
 \bigl((2s+1)-s-(s+1)\bigr)\Tr Y_0^{-1}\Pi=0 .
\]
This proves~\eqref{eq:Phi-decreasing}, and the proof is complete.
\end{proof}

We can now pass from the smallest block to an arbitrary block $B$.

\begin{proof}[Proof of Theorem~\ref{thm:det}]
As noted above, we may take $t=1$. We may also assume that $M>0$. Indeed, for
$\varepsilon>0$, the matrix $M+\varepsilon I_{2n}$ is admissible and positive
definite, by Lemma~\ref{lem:reductions}(ii), and the sum of its diagonal
blocks is $S+2\varepsilon I_n$. If the inequality holds for this matrix, then
\[
 \det\bigl((1+\varepsilon)I_{2n}+M\bigr)
 \geq
 \det\bigl((1+2\varepsilon)I_n+S\bigr),
\]
and the inequality for $M$ follows by letting $\varepsilon\to0$.

Since $M>0$, we have $A>0$. Let $S_0=A+B_0$. By~\eqref{eq:det-M0} and
Lemma~\ref{lem:det-smallest},
\begin{equation}\label{eq:det-smallest}
 \det(I_{2n}+M_0)\geq\det(I_n+S_0).
\end{equation}
In general, Lemma~\ref{lem:positivity} gives $B\geq B_0$. We write
\[
 B=B_0+E,
 \qquad
 E\geq0,
\]
and we express both determinants by means of $E$. The Schur complement of the
block $I+A$ in the matrix
\[
 I_{2n}+M=\begin{bmatrix}I+A&N\\N^*&I+B_0+E\end{bmatrix}
\]
is $Z_1+E$, where
\[
 Z_1=I+B_0-N^*(I+A)^{-1}N .
\]
Moreover, $I_n+S=Z_2+E$, where $Z_2=I+A+B_0$. Hence, by~\eqref{eq:schur-det},
\begin{equation}\label{eq:det-E}
 \det(I_{2n}+M)=\det(I+A)\,\det(Z_1+E)
 \qquad\text{and}\qquad
 \det(I_n+S)=\det(Z_2+E).
\end{equation}
For $E=0$, these formulas become
\begin{equation}\label{eq:det-E0}
 \det(I_{2n}+M_0)=\det(I+A)\,\det Z_1
 \qquad\text{and}\qquad
 \det(I_n+S_0)=\det Z_2 .
\end{equation}

Let us compare $Z_1$ and $Z_2$. By~\eqref{eq:order}, $(I+A)^{-1}\leq A^{-1}$.
Since $B_0=N^*A^{-1}N$, we get
\[
 Z_1=I+N^*\bigl(A^{-1}-(I+A)^{-1}\bigr)N\geq I
\]
and
\[
 Z_2-Z_1=A+N^*(I+A)^{-1}N\geq0 .
\]
Thus $Z_2\geq Z_1>0$, and $Z_1^{-1}\geq Z_2^{-1}$ by~\eqref{eq:order}. On the
other hand, for $i=1,2$,
\[
 \frac{\det(Z_i+E)}{\det Z_i}
 =
 \det(I+Z_i^{-1}E)
 =
 \det\bigl(I+E^{1/2}Z_i^{-1}E^{1/2}\bigr),
\]
where the last equality is Sylvester's identity. Since
\[
 I+E^{1/2}Z_1^{-1}E^{1/2}\geq I+E^{1/2}Z_2^{-1}E^{1/2},
\]
the second part of~\eqref{eq:order} yields
\[
 \frac{\det(Z_1+E)}{\det Z_1}\geq\frac{\det(Z_2+E)}{\det Z_2}.
\]
We combine this estimate with~\eqref{eq:det-E}, \eqref{eq:det-E0}
and~\eqref{eq:det-smallest}. The result is
\[
 \frac{\det(I_{2n}+M)}{\det(I_n+S)}
 =
 \frac{\det(I+A)\det(Z_1+E)}{\det(Z_2+E)}
 \geq
 \frac{\det(I+A)\det Z_1}{\det Z_2}
 =
 \frac{\det(I_{2n}+M_0)}{\det(I_n+S_0)}
 \geq1 .
\]
This is the desired inequality.
\end{proof}

\subsection*{From determinants to Schatten norms}

It remains to write $x^p$ as an integral of logarithms. This use of
determinants is classical; see Kleme\v{s}~\cite[Section~1]{Klemes} and the
references given there. The formula that we need can be found in
Sra~\cite[formula~(2.7)]{Sra}. We include the short proof, because
Section~\ref{sec:2-3} uses the same computation.

\begin{lemma}\label{lem:integral}
Let $1<p<2$, and let
\[
 c_p=\frac p\pi\,\sin\bigl((p-1)\pi\bigr)>0 .
\]
Then, for every $x\geq0$,
\begin{equation}\label{eq:integral}
 x^p=c_p\int_0^\infty\Bigl[\frac xt-\log\Bigl(1+\frac xt\Bigr)\Bigr]
 t^{p-1}\,dt .
\end{equation}
\end{lemma}

\begin{proof}
For $x=0$, both sides are equal to $0$. Let $x>0$, and put
\[
 f(y)=y-\log(1+y),
 \qquad
 y\geq0 .
\]
Since
\[
 f(0)=0
 \qquad\text{and}\qquad
 0\leq f'(y)=\frac y{1+y}\leq\min\{1,y\},
\]
we have
\[
 0\leq f(y)\leq\min\Bigl\{y,\frac{y^2}2\Bigr\}.
\]
As $1<p<2$, this shows that
$f(y)\,y^{-p}$ tends to $0$ as $y\to0$ and as $y\to\infty$. The substitution
$t=x/y$ and an integration by parts therefore give
\[
 \int_0^\infty\Bigl[\frac xt-\log\Bigl(1+\frac xt\Bigr)\Bigr]t^{p-1}\,dt
 =
 x^p\int_0^\infty f(y)\,y^{-p-1}\,dy
 =
 \frac{x^p}p\int_0^\infty\frac{y^{1-p}}{1+y}\,dy .
\]
We now use Euler's formula
\begin{equation}\label{eq:Euler}
 \int_0^\infty\frac{y^{r-1}}{1+y}\,dy=\frac\pi{\sin(r\pi)},
 \qquad
 0<r<1 .
\end{equation}
For $r=2-p$, we have $\sin(r\pi)=\sin\bigl((p-1)\pi\bigr)$. Hence the last
expression is equal to $x^p/c_p$, and~\eqref{eq:integral} is proved.
\end{proof}

We are ready to answer Question~\ref{q:BL} for $1<p<2$.

\begin{theorem}\label{cor:1-2}
Let $M$ be admissible, and let $1<p<2$. Then
\[
 \norm{M}_p\leq\norm{A+B}_p .
\]
Equality holds if and only if $AB=Q$.
\end{theorem}

\begin{proof}
We apply~\eqref{eq:integral} to each eigenvalue of $M$, and we add the
results. By~\eqref{eq:logdet}, we obtain
\[
 \Tr M^p
 =
 c_p\int_0^\infty
 \Bigl[\frac{\Tr M}t-\log\det\Bigl(I_{2n}+\frac Mt\Bigr)\Bigr]
 t^{p-1}\,dt .
\]
For the eigenvalues of $S$, the same computation gives
\[
 \Tr S^p
 =
 c_p\int_0^\infty
 \Bigl[\frac{\Tr S}t-\log\det\Bigl(I_n+\frac St\Bigr)\Bigr]
 t^{p-1}\,dt .
\]
Since $\Tr M=\Tr S$, the difference of these two formulas is
\begin{equation}\label{eq:Dp-integral}
 D_p
 =
 c_p\int_0^\infty
 \log\frac{\det(I_{2n}+M/t)}{\det(I_n+S/t)}\;t^{p-1}\,dt .
\end{equation}
By Theorem~\ref{thm:det}, the integrand is nonnegative. Therefore
$D_p\geq0$, which is the desired inequality.

Suppose now that $D_p=0$. Since the integrand in~\eqref{eq:Dp-integral} is
continuous and nonnegative, it vanishes for every $t>0$. This means that the
two determinants are equal, and hence
\[
 \det(tI_{2n}+M)
 =
 t^{2n}\det\Bigl(I_{2n}+\frac Mt\Bigr)
 =
 t^{2n}\det\Bigl(I_n+\frac St\Bigr)
 =
 t^n\det(tI_n+S),
 \qquad
 t>0 .
\]
Both ends are polynomials in $t$, so they are equal for every $t\in\C$.
Consequently, the eigenvalues of $M$ are the eigenvalues of $S$ together with
$n$ zeros. Thus condition~(v) of Proposition~\ref{prop:equality} holds, and
$AB=Q$. The converse is~\eqref{eq:all-p}.
\end{proof}

\section{\texorpdfstring{The range $2<p<3$}{The range 2 < p < 3}}
\label{sec:2-3}

The next interval is $2<p<3$. In this range, determinants no longer help.
Indeed, for $p>2$ the integral in~\eqref{eq:integral} diverges as
$t\to\infty$, and it has to be modified. If we replace the function
$y-\log(1+y)$ by
\[
 \frac{y^2}2-y+\log(1+y)
\]
in the proof of Lemma~\ref{lem:integral}, we obtain
\[
 x^p
 =
 \frac p\pi\,\sin\bigl((p-2)\pi\bigr)
 \int_0^\infty
 \Bigl[\frac{x^2}{2t^2}-\frac xt+\log\Bigl(1+\frac xt\Bigr)\Bigr]
 t^{p-1}\,dt .
\]
The constant is positive, but the logarithm appears with the opposite sign.
Hence Theorem~\ref{thm:det} goes in the wrong direction.

A new idea is needed, and the formulas for $p=2$ and $p=3$ suggest one. Let
$M$ be admissible, and let $\widehat S=S\oplus S$ as in
Section~\ref{sec:integers}. By Lemma~\ref{lem:D23},
\[
 D_2=\Tr M\bigl(\widehat S-M\bigr)
 \qquad\text{and}\qquad
 D_3=3\Tr M^2\bigl(\widehat S-M\bigr).
\]
Between these two exponents, it is natural to consider the same trace with
the factor $M^{p-1}$ in place of $M$ and $M^2$. This leads to
a strategy in two parts. The first part is to show that, for every $p>2$,
\[
 D_p\geq(p-1)\Tr M^{p-1}\bigl(\widehat S-M\bigr).
\]
This is a consequence of the convexity of $x^{p-1}$. The second part is to
show that, for $2<p<3$,
\[
 \Tr M^{p-1}\bigl(\widehat S-M\bigr)\geq0 .
\]
This is more delicate, and it requires a trace inequality for normal
matrices.

\subsection*{\texorpdfstring{A lower bound for $D_p$}{A lower bound for Dp}}

We start with the first part. It is a variant of Klein's
inequality~\cite[Theorem~2.11]{Carlen}, with the additional factor $M$.

\begin{lemma}\label{lem:tangent}
Let $M$ be admissible, and let $p>2$. Then
\begin{equation}\label{eq:tangent}
 D_p\geq(p-1)\Tr M^{p-1}\bigl(\widehat S-M\bigr).
\end{equation}
\end{lemma}

\begin{proof}
We use the tangent lines of $x^{p-1}$. Let $(v_i)$ be an orthonormal basis of
$\C^{2n}$ such that
\[
 Mv_i=m_iv_i,
 \qquad
 m_i\geq0,
 \qquad
 1\leq i\leq2n .
\]
Since $x^{p-1}$ is convex on $[0,\infty)$, its graph lies above the tangent
line at $m_i$. Thus
\[
 x^{p-1}\geq m_i^{p-1}+(p-1)m_i^{p-2}(x-m_i),
 \qquad
 x\geq0 .
\]
The eigenvalues of $\widehat S$ are nonnegative, so that $x$ can be replaced
by the matrix $\widehat S$. In particular,
\[
 \inner{\widehat S^{\,p-1}v_i}{v_i}
 \geq
 m_i^{p-1}+(p-1)m_i^{p-2}\bigl(\inner{\widehat S\,v_i}{v_i}-m_i\bigr).
\]
We multiply this inequality by $m_i$, and we take the sum over $i$. Since
$Mv_i=m_iv_i$, we have
\[
 \sum_{i=1}^{2n}m_i\inner{\widehat S^{\,p-1}v_i}{v_i}=\Tr M\widehat S^{\,p-1}
 \qquad\text{and}\qquad
 \sum_{i=1}^{2n}m_i^{p-1}\inner{\widehat S\,v_i}{v_i}=\Tr M^{p-1}\widehat S .
\]
Hence
\[
 \Tr M\widehat S^{\,p-1}
 \geq
 \Tr M^p+(p-1)\Tr M^{p-1}\bigl(\widehat S-M\bigr).
\]
It remains to compute the left side. Since $\widehat S^{\,p-1}=S^{p-1}\oplus
S^{p-1}$, we have
\[
 \Tr M\widehat S^{\,p-1}=\Tr AS^{p-1}+\Tr BS^{p-1}=\Tr S^p .
\]
This proves~\eqref{eq:tangent}.
\end{proof}

Hence $D_p\geq0$ as soon as the right side of~\eqref{eq:tangent} is
nonnegative.

\subsection*{The trace inequality}

Before the second part, we prepare its main tool. Let $N$ be a normal matrix
with $Q=N^*N$. For a positive definite matrix $Y$, put
\[
 K(Y)=NY^{-1}N^*
 \qquad\text{and}\qquad
 L(Y)=Y^{-1/2}QY^{-1/2}.
\]
Both matrices will appear in the second part, when the blocks of $M$ are
used. They are unitarily similar. Indeed, let $Z=NY^{-1/2}$, and let
$Z=W\abs Z$ be a polar decomposition with $W$ unitary. Then
\begin{equation}\label{eq:KL}
 K(Y)=ZZ^*=W\abs Z^2W^*=W(Z^*Z)W^*=W\,L(Y)\,W^* .
\end{equation}
In particular, $K(Y)$ and $L(Y)$ have the same eigenvalues. If $N$ and $Y$
commute, then these matrices are equal. In general, they are different, and
the theorem below shows that the first one puts more weight on the large
eigenvalues of $Y$.

Let us first recall a definition. A continuous function
$h:[0,\infty)\to[0,\infty)$ is called operator monotone if, for matrices of
every size,
\[
 0\leq Y_1\leq Y_2
 \qquad\text{implies}\qquad
 h(Y_1)\leq h(Y_2).
\]
For such a function, Hansen's inequality~\cite{Hansen} states that
\begin{equation}\label{eq:Hansen}
 G^*h(Y)G\leq h(G^*YG),
 \qquad
 Y\geq0,
 \qquad
 \norm{G}_\infty\leq1 ;
\end{equation}
see also~\cite[Chapter~V]{Bhatia}.

\begin{theorem}\label{thm:trace}
Let $N\in\Mn$ be normal, let $Q=N^*N$, and let $Y\in\Mn$ be positive
definite. Let $h:[0,\infty)\to[0,\infty)$ be operator monotone, and let $g$
be a nondecreasing real function on $[0,\infty)$. Then
\[
 \Tr g(Y)\,h\bigl(NY^{-1}N^*\bigr)
 \geq
 \Tr g(Y)\,h\bigl(Y^{-1/2}QY^{-1/2}\bigr).
\]
\end{theorem}

For $h(x)=x$, this is a special case of a rearrangement inequality of
Bourin~\cite[Theorem~1.2]{Bourin2006}.

As in Lemma~\ref{lem:det-smallest}, the idea of the proof is to raise the
smallest eigenvalues, this time those of $Y$. The new matrix is scalar on
the span of the corresponding eigenvectors, and there the comparison is
easy.

\begin{proof}
By~\eqref{eq:KL}, $h\bigl(K(Y)\bigr)=W\,h\bigl(L(Y)\bigr)\,W^*$. Therefore
\begin{equation}\label{eq:same-trace}
 \Tr h\bigl(K(Y)\bigr)=\Tr h\bigl(L(Y)\bigr).
\end{equation}
In other words, there is equality in the theorem when $g$ is constant.

\emph{Step 1: reduction to a projection.} Consider the spectral decomposition
\[
 Y=\sum_{j=1}^my_jP_j,
 \qquad
 0<y_1<\cdots<y_m,
\]
and put $E_i=P_i+\cdots+P_m$ for $2\leq i\leq m$. Then
\[
 g(Y)=\sum_{j=1}^mg(y_j)P_j
 =
 g(y_1)I+\sum_{i=2}^m\bigl(g(y_i)-g(y_{i-1})\bigr)E_i,
\]
because the coefficient of $P_j$ on the right side is a telescoping sum.
By~\eqref{eq:same-trace}, the term $g(y_1)I$ gives the same contribution to
both sides of the theorem. The other coefficients $g(y_i)-g(y_{i-1})$ are
nonnegative, since $g$ is nondecreasing. Hence it suffices to prove that
\begin{equation}\label{eq:projection}
 \Tr E\,h\bigl(K(Y)\bigr)\geq\Tr E\,h\bigl(L(Y)\bigr)
\end{equation}
for each of the projections $E=E_i$.

\emph{Step 2: raising the small eigenvalues.} Let $E=E_i$ and $c=y_i$, and
let
\[
 Y_c=\sum_{j=1}^m\max\{y_j,c\}\,P_j=c\,(I-E)+\sum_{j\geq i}y_jP_j .
\]
Then
\[
 Y_c\geq Y
 \qquad\text{and}\qquad
 Y_c\geq cI .
\]
We shall prove the two estimates
\begin{equation}\label{eq:K-estimate}
 \Tr h\bigl(K(Y_c)\bigr)
 \leq
 \Tr E\,h\bigl(K(Y)\bigr)+\Tr(I-E)\,h(c^{-1}Q)
\end{equation}
and
\begin{equation}\label{eq:L-estimate}
 \Tr h\bigl(L(Y_c)\bigr)
 \geq
 \Tr E\,h\bigl(L(Y)\bigr)+\Tr(I-E)\,h(c^{-1}Q).
\end{equation}
By~\eqref{eq:same-trace}, applied to $Y_c$, the two left sides are equal.
Since the last term is the same in both estimates, they
imply~\eqref{eq:projection}.

\emph{Step 3: the estimate for $K$.} By~\eqref{eq:order},
$Y_c^{-1}\leq Y^{-1}$ and $Y_c^{-1}\leq c^{-1}I$. The first inequality gives
\[
 K(Y_c)=NY_c^{-1}N^*\leq NY^{-1}N^*=K(Y).
\]
Since $N$ is normal, the second one gives
\[
 K(Y_c)\leq c^{-1}NN^*=c^{-1}Q .
\]
As $h$ is operator monotone, it follows that
\[
 h\bigl(K(Y_c)\bigr)\leq h\bigl(K(Y)\bigr)
 \qquad\text{and}\qquad
 h\bigl(K(Y_c)\bigr)\leq h(c^{-1}Q).
\]
We multiply the first inequality by $E$ and the second one by $I-E$. Then we
take the traces, and we add the results. This is~\eqref{eq:K-estimate}.

\emph{Step 4: the estimate for $L$.} Let
\[
 G=Y^{1/2}Y_c^{-1/2}
 \qquad\text{and}\qquad
 G_1=c^{1/2}Y_c^{-1/2}.
\]
Since $Y$ and $Y_c$ commute, the inequalities $Y\leq Y_c$ and $cI\leq Y_c$
yield
\[
 0\leq G\leq I
 \qquad\text{and}\qquad
 0\leq G_1\leq I .
\]
The matrix $Y_c$ is equal to $Y$ on the range of $E$, and to $cI$ on the
range of $I-E$. Therefore
\[
 GE=EG=E
 \qquad\text{and}\qquad
 G_1(I-E)=(I-E)G_1=I-E .
\]
Moreover, the definition of $L$ gives
\[
 G\,L(Y)\,G=L(Y_c)=G_1\,(c^{-1}Q)\,G_1 .
\]
By Hansen's inequality~\eqref{eq:Hansen},
\[
 h\bigl(L(Y_c)\bigr)\geq G\,h\bigl(L(Y)\bigr)\,G
 \qquad\text{and}\qquad
 h\bigl(L(Y_c)\bigr)\geq G_1\,h(c^{-1}Q)\,G_1 .
\]
We multiply the first inequality by $E$, and we take the trace. Since
$GEG=E$, we obtain
\[
 \Tr E\,h\bigl(L(Y_c)\bigr)
 \geq
 \Tr GEG\,h\bigl(L(Y)\bigr)
 =
 \Tr E\,h\bigl(L(Y)\bigr).
\]
In the same way, the second inequality leads to
\[
 \Tr(I-E)\,h\bigl(L(Y_c)\bigr)\geq\Tr(I-E)\,h(c^{-1}Q).
\]
The sum of these two estimates is~\eqref{eq:L-estimate}.
\end{proof}

\subsection*{The sign of the lower bound}

We can now carry out the second part. It concerns the trace
\[
 \Tr M^{p-1}\bigl(\widehat S-M\bigr),
 \qquad
 2<p<3 .
\]
Here $1<p-1<2$. As in Section~\ref{sec:1-2}, the power $x^{p-1}$ can be written as an
integral, this time of the functions
\[
 \frac{x^2}{x+t},
 \qquad
 t>0 .
\]
After a rescaling, we only have to study the function $x^2/(1+x)$.

\begin{proposition}\label{prop:resolvent}
Let $M$ be admissible, and let $g(x)=x^2/(1+x)$ for $x\geq0$. Then
\[
 \Tr g(M)\bigl(\widehat S-M\bigr)\geq0 .
\]
\end{proposition}

\begin{proof}
The idea is to compute this trace with the blocks of $M$. Two kinds of terms
will appear. The first ones are nonnegative by the case $p=2$, applied to
another admissible matrix. The second ones are controlled by
Theorem~\ref{thm:trace}.

We may assume that $M>0$. Indeed, for $\varepsilon>0$, the matrix
$M+\varepsilon I_{2n}$ is admissible and positive definite by
Lemma~\ref{lem:reductions}(ii), and $\widehat S$ becomes
$\widehat S+2\varepsilon I_{2n}$. Both matrices depend continuously on
$\varepsilon$, and we let $\varepsilon\to0$ at the end.

\emph{Step 1: the diagonal blocks.} Together with $g$, we use the function
\[
 k(x)=\frac x{1+x},
 \qquad
 x\geq0 .
\]
The two functions are related by
\begin{equation}\label{eq:g-k}
 g(x)=x\,k(x)=x-k(x).
\end{equation}
Hence
\[
 \Tr g(M)\bigl(\widehat S-M\bigr)
 =
 \Tr M\bigl(\widehat S-M\bigr)-\Tr k(M)\widehat S+\Tr k(M)M .
\]
The first term on the right side is $D_2=2\Tr(AB-Q)$, by~\eqref{eq:D2}. The
last one is equal to $\Tr M-\Tr k(M)$, again by~\eqref{eq:g-k}. Since
$\Tr M=\Tr A+\Tr B$, we get
\begin{equation}\label{eq:trace-k}
 \Tr g(M)\bigl(\widehat S-M\bigr)
 =
 2\Tr(AB-Q)+\Tr A+\Tr B-\Tr k(M)\bigl(I+\widehat S\bigr).
\end{equation}

Since $I+\widehat S$ is block diagonal, only the diagonal blocks of $k(M)$
are needed. We have
\[
 k(M)=I-(I+M)^{-1}
 \qquad\text{and}\qquad
 I+M=\begin{bmatrix}I+A&N\\N^*&I+B\end{bmatrix}.
\]
As in~\eqref{eq:T-inverse}, the diagonal blocks of $(I+M)^{-1}$ are the
inverses of the two Schur complements, that is,
\[
 (I+M)^{-1}
 =
 \begin{bmatrix}(I+R')^{-1}&*\\ *&(I+R)^{-1}\end{bmatrix},
\]
where
\[
 R'=A-N(I+B)^{-1}N^*
 \qquad\text{and}\qquad
 R=B-N^*(I+A)^{-1}N .
\]
Since $M>0$, we have $(I+M)^{-1}<I$. The diagonal blocks satisfy the same
inequality, so that $R'>0$ and $R>0$. Moreover, the diagonal blocks of
$k(M)$ are $k(R')$ and $k(R)$. Therefore
\[
 \Tr k(M)\bigl(I+\widehat S\bigr)
 =
 \Tr k(R')(I+S)+\Tr k(R)(I+S).
\]
We insert this formula into~\eqref{eq:trace-k}, and we find
\[
 \Tr g(M)\bigl(\widehat S-M\bigr)=\Theta+\Theta',
\]
with
\[
 \Theta=\Tr(AB-Q)+\Tr B-\Tr k(R)(I+S)
\]
and
\[
 \Theta'=\Tr(AB-Q)+\Tr A-\Tr k(R')(I+S).
\]

The numbers $\Theta$ and $\Theta'$ play symmetric roles. Indeed, $\Theta'$
is obtained from $\Theta$ by interchanging $A$ and $B$ and by replacing $N$
by $N^*$, and the matrix
\[
 \begin{bmatrix}B&N^*\\N&A\end{bmatrix}
\]
is also admissible and positive definite. Hence it suffices to prove that
$\Theta\geq0$.

\emph{Step 2: a formula for $\Theta$.} Put
\[
 U=(I+A)^{-1}.
\]
Then $B=R+N^*UN$, and $I+S=(I+R)+A+N^*UN$. Since $k(R)(I+R)=R$, we get
\[
 \Tr k(R)(I+S)=\Tr R+\Tr A\,k(R)+\Tr N^*UN\,k(R).
\]
As $\Tr B-\Tr R=\Tr N^*UN$, it follows that
\begin{equation}\label{eq:Theta-0}
 \Theta=\Tr(AB-Q)-\Tr A\,k(R)+\Tr N^*UN-\Tr N^*UN\,k(R).
\end{equation}
By~\eqref{eq:g-k}, $k(R)=R-g(R)$. Consequently,
\[
 \Tr AB-\Tr A\,k(R)
 =
 \Tr A(B-R)+\Tr A\,g(R)
 =
 \Tr AN^*UN+\Tr A\,g(R).
\]
With this identity, \eqref{eq:Theta-0} becomes
\begin{equation}\label{eq:Theta}
 \Theta
 =
 \bigl[\Tr(I+A)N^*UN-\Tr Q\bigr]
 +
 \bigl[\Tr A\,g(R)-\Tr N^*UN\,k(R)\bigr].
\end{equation}
We now show that both brackets are nonnegative.

\emph{Step 3: the first bracket.} This is the case $p=2$ for another matrix,
namely
\[
 \begin{bmatrix}I+A&N\\N^*&N^*(I+A)^{-1}N\end{bmatrix}.
\]
It is admissible by Lemma~\ref{lem:positivity}. Hence
Proposition~\ref{prop:equality} and~\eqref{eq:D2} yield
\[
 \Tr(I+A)N^*UN-\Tr Q\geq0 .
\]

\emph{Step 4: the second bracket.} We have to show that
\begin{equation}\label{eq:second-bracket}
 \Tr N^*UN\,k(R)\leq\Tr A\,g(R).
\end{equation}
For $Y=R$, the two matrices of Theorem~\ref{thm:trace} are
\[
 ZZ^*=NR^{-1}N^*
 \qquad\text{and}\qquad
 Z^*Z=R^{-1/2}QR^{-1/2},
 \qquad
 Z=NR^{-1/2}.
\]
We start with a comparison between $A$ and $ZZ^*$. Put
\[
 F=A(I+A).
\]
Then $F^{-1}=A^{-1}-U$. Since $B\geq N^*A^{-1}N$ by
Lemma~\ref{lem:positivity}, we have
\[
 R=B-N^*UN\geq N^*A^{-1}N-N^*UN=N^*F^{-1}N .
\]
By the same lemma,
\[
 \begin{bmatrix}F&N\\N^*&R\end{bmatrix}\geq0 .
\]
Interchanging the block rows and the block columns, and applying the lemma
once more, we find
\begin{equation}\label{eq:F-lower}
 A(I+A)=F\geq NR^{-1}N^*=ZZ^* .
\end{equation}

We now solve this inequality for $A$. Let
\[
 h(x)=\frac{\sqrt{1+4x}-1}2,
 \qquad
 x\geq0 .
\]
This is the nonnegative solution of the equation
\begin{equation}\label{eq:h}
 h(x)\bigl(1+h(x)\bigr)=x .
\end{equation}
In particular, $h(F)=A$. The square root is operator
monotone~\cite[Chapter~V]{Bhatia}. Since $2h(X)+I=(I+4X)^{1/2}$ for
$X\geq0$, the function $h$ is also operator monotone.
Therefore~\eqref{eq:F-lower} yields
\begin{equation}\label{eq:A-lower}
 A\geq h(ZZ^*).
\end{equation}

We prove~\eqref{eq:second-bracket} by means of the three estimates
\begin{align*}
 \Tr N^*UN\,k(R)
 &\leq\Tr h(Z^*Z)\,g(R)\\
 &\leq\Tr h(ZZ^*)\,g(R)\\
 &\leq\Tr A\,g(R).
\end{align*}
The last one follows from~\eqref{eq:A-lower}, because $g(R)\geq0$. The
second one is Theorem~\ref{thm:trace} with $Y=R$, because $g$ is
nondecreasing.

For the first estimate, we use~\eqref{eq:A-lower} again. By~\eqref{eq:order},
\[
 U=(I+A)^{-1}\leq\bigl(I+h(ZZ^*)\bigr)^{-1}.
\]
We multiply by $Z^*$ on the left and by $Z$ on the right, and we use the
identity $Z^*f(ZZ^*)=f(Z^*Z)Z^*$, which holds for every continuous function
$f$. This gives
\[
 Z^*UZ\leq\bigl(I+h(Z^*Z)\bigr)^{-1}Z^*Z=h(Z^*Z),
\]
where the last equality is~\eqref{eq:h}. On the other hand, $N=ZR^{1/2}$,
and $R^{1/2}k(R)R^{1/2}=g(R)$ by~\eqref{eq:g-k}. Hence
\[
 \Tr N^*UN\,k(R)=\Tr Z^*UZ\,g(R)\leq\Tr h(Z^*Z)\,g(R).
\]
This proves~\eqref{eq:second-bracket}, and~\eqref{eq:Theta} gives
$\Theta\geq0$.
\end{proof}

It remains to integrate, as in Section~\ref{sec:1-2}.

\begin{theorem}\label{cor:2-3}
Let $M$ be admissible, and let $2<p<3$. Then
\[
 \norm{M}_p\leq\norm{A+B}_p .
\]
Equality holds if and only if $AB=Q$.
\end{theorem}

\begin{proof}
Let $x>0$. The substitution $t=xu$ and Euler's formula~\eqref{eq:Euler} with
$r=p-2$ give
\[
 \int_0^\infty\frac{x^2}{x+t}\,t^{p-3}\,dt
 =
 x^{p-1}\int_0^\infty\frac{u^{p-3}}{1+u}\,du
 =
 \frac{\pi\,x^{p-1}}{\sin\bigl((p-2)\pi\bigr)} .
\]
Since $x^2/(x+t)=t\,g(x/t)$, we obtain, for every $x\geq0$,
\begin{equation}\label{eq:integral-23}
 x^{p-1}=d_p\int_0^\infty g\Bigl(\frac xt\Bigr)\,t^{p-2}\,dt,
 \qquad
 d_p=\frac1\pi\,\sin\bigl((p-2)\pi\bigr)>0 .
\end{equation}

For $t>0$, put
\[
 \tau(t)=\Tr g\Bigl(\frac Mt\Bigr)\bigl(\widehat S-M\bigr).
\]
The matrix $M/t$ is admissible. By Proposition~\ref{prop:resolvent}, applied
to $M/t$, we have
\[
 \tau(t)
 =
 t\,\Tr g\Bigl(\frac Mt\Bigr)\Bigl(\frac{\widehat S}t-\frac Mt\Bigr)
 \geq0 .
\]
Lemma~\ref{lem:tangent} and~\eqref{eq:integral-23} now give
\begin{equation}\label{eq:Dp-23}
 D_p
 \geq
 (p-1)\Tr M^{p-1}\bigl(\widehat S-M\bigr)
 =
 (p-1)\,d_p\int_0^\infty\tau(t)\,t^{p-2}\,dt
 \geq0 .
\end{equation}
This is the desired inequality.

Suppose now that $D_p=0$. Then the integral in~\eqref{eq:Dp-23} is equal to
zero. Since $\tau$ is continuous and nonnegative,
\[
 \tau(t)=0
 \qquad\text{for every } t>0 .
\]
For every $x\geq0$, $t\,g(x/t)=x^2/(x+t)$ tends to $x$ as $t\to0$. Hence
$t\,g(M/t)$ tends to $M$, and
\[
 \Tr M\bigl(\widehat S-M\bigr)=\lim_{t\to0}t\,\tau(t)=0 .
\]
By~\eqref{eq:D2}, this means that $D_2=0$, and
Proposition~\ref{prop:equality} gives $AB=Q$. The converse
is~\eqref{eq:all-p}.
\end{proof}

\section{A characterization of normal matrices}
\label{sec:normality}

For $p=2$, Bourin and Lee~\cite[Proposition~3.4]{BourinLee2022} proved that
inequality~\eqref{eq:partial-trace-ineq} characterizes normal matrices. We
now extend this result to $1<p\leq3$. The exponent $p=1$ is excluded, because
both sides of~\eqref{eq:partial-trace-ineq} are then equal to $\Tr(A+B)$ for
every block $X$.

\begin{theorem}\label{cor:normality}
Let $1<p\leq3$ and $X\in\Mn$. Then
\[
 \norm{\begin{bmatrix}A&X\\X^*&B\end{bmatrix}}_p\leq\norm{A+B}_p
\]
for all $A,B\in\Mn$ for which the block matrix is positive semidefinite if
and only if $X$ is normal.
\end{theorem}

\begin{proof}
If $X$ is normal, the inequality holds by Theorems~\ref{thm:integers},
\ref{cor:1-2} and~\ref{cor:2-3}.

Conversely, suppose that the inequality holds for all such $A$ and $B$. As
Bourin and Lee did for $p=2$, we apply it with $A=\abs{X^*}$ and $B=\abs X$.
Let $X=W\abs X$ be a polar decomposition with $W$ unitary. Then
$\abs{X^*}=W\abs XW^*$, and the block matrix can be factorized as
\[
 \begin{bmatrix}\abs{X^*}&X\\X^*&\abs X\end{bmatrix}
 =
 J\abs XJ^*\geq0,
 \qquad
 J=\begin{bmatrix}W\\I\end{bmatrix}.
\]
Since $J^*J=2I$, the nonzero eigenvalues of this matrix are those of
\[
 \abs X^{1/2}J^*J\abs X^{1/2}=2\abs X .
\]
Hence its Schatten $p$-norm is $2\norm X_p$, and the inequality becomes
\[
 2\norm X_p\leq\norm{\abs{X^*}+\abs X}_p .
\]
In terms of traces, this means that
\begin{equation}\label{eq:midpoint}
 \Tr\abs X^p\leq\Tr\Bigl(\frac{\abs{X^*}+\abs X}2\Bigr)^p .
\end{equation}

On the other hand, the function $\abs x^p$ is strictly convex on $\mathbb R$,
because $p>1$. Hence the function $Y\mapsto\Tr\abs Y^p$ is strictly convex on
the Hermitian matrices~\cite[Theorem~2.10]{Carlen}. If
$\abs{X^*}\neq\abs X$, then
\[
 \Tr\Bigl(\frac{\abs{X^*}+\abs X}2\Bigr)^p
 <
 \frac12\Tr\abs{X^*}^p+\frac12\Tr\abs X^p
 =
 \Tr\abs X^p,
\]
which contradicts~\eqref{eq:midpoint}. Therefore $\abs{X^*}=\abs X$, and $X$
is normal.
\end{proof}

\section*{Declarations}

\subsection*{Conflict of interest}
The author declares that there is no conflict of interest.

\subsection*{Funding}
The author received no specific funding for this work.

\subsection*{Data availability}
No datasets were generated or analyzed during the current study.

\subsection*{Author contributions}
The author was responsible for the conception of the work, directed the
development of the mathematical results and the proofs, selected and verified
all the arguments, and determined the structure and the final form of the
manuscript.

\section*{Declaration of generative AI and AI-assisted technologies in the
writing process}

During the preparation of this manuscript, the author used Claude (Anthropic),mainly to improve the language and the organization, and to assist with the development and simplification of the proofs, the calculations, and the numerical verification. The author reviewed and verified all AI-assisted
contributions and takes full responsibility for the results and the content
of the manuscript.


\begin{thebibliography}{99}

\bibitem{AouichaouiLee}
M.~A. Aouichaoui and E.-Y. Lee,
\emph{Solutions to some open problems in matrix analysis},
Internat. J. Math., in press, 2650085,
\url{https://doi.org/10.1142/S0129167X26500850};
arXiv:2609.20094.

\bibitem{Bhatia}
R.~Bhatia,
\emph{Matrix Analysis},
Graduate Texts in Mathematics \textbf{169}, Springer, New York, 1997.

\bibitem{Bourin2006}
J.-C. Bourin,
\emph{Matrix versions of some classical inequalities},
Linear Algebra Appl. \textbf{416} (2006), no.~2--3, 890--907.

\bibitem{BourinLee2013}
J.-C. Bourin and E.-Y. Lee,
\emph{Decomposition and partial trace of positive matrices with Hermitian
blocks},
Internat. J. Math. \textbf{24} (2013), no.~1, 1350010.

\bibitem{BourinLee2022}
J.-C. Bourin and E.-Y. Lee,
\emph{Eigenvalue inequalities for positive block matrices with the
inradius of the numerical range},
Internat. J. Math. \textbf{33} (2022), no.~1, 2250009.

\bibitem{BourinLeeLin}
J.-C. Bourin, E.-Y. Lee and M.~Lin,
\emph{On a decomposition lemma for positive semi-definite block-matrices},
Linear Algebra Appl. \textbf{437} (2012), no.~7, 1906--1912.

\bibitem{BourinLeeLin2013}
J.-C. Bourin, E.-Y. Lee and M.~Lin,
\emph{Positive matrices partitioned into a small number of Hermitian blocks},
Linear Algebra Appl. \textbf{438} (2013), no.~5, 2591--2598.

\bibitem{BourinMhanna}
J.-C. Bourin and A.~Mhanna,
\emph{Positive block matrices and numerical ranges},
C. R. Math. Acad. Sci. Paris \textbf{355} (2017), no.~10, 1077--1081.

\bibitem{Carlen}
E.~A. Carlen,
\emph{Trace inequalities and quantum entropy: an introductory course}, in:
\emph{Entropy and the Quantum}, Contemp. Math. \textbf{529}, Amer. Math.
Soc., Providence, RI, 2010, pp.~73--140.

\bibitem{Colbrook}
M.~J. Colbrook,
\emph{MI-04: A universal block-norm characterization of essentially Hermitian
matrices}, 11 September 2026, in: A.~Townsend, \emph{Open Problems in
Numerical Linear Algebra}, GitHub repository,
\url{https://github.com/ajt60gaibb/OpenProblemsInNLA/tree/main/matrix-inequalities-and-norms/MI-04},
accessed 25 December 2026.

\bibitem{Gumus}
M.~Gumus, J.~Liu, S.~Raouafi and T.-Y. Tam,
\emph{Positive semi-definite $2\times2$ block matrices and norm inequalities},
Linear Algebra Appl. \textbf{551} (2018), 83--91.

\bibitem{Hansen}
F.~Hansen,
\emph{An operator inequality},
Math. Ann. \textbf{246} (1980), 249--250.

\bibitem{Hayashi}
T.~Hayashi,
\emph{On a norm inequality for a positive block-matrix},
Linear Algebra Appl. \textbf{566} (2019), 86--97.

\bibitem{Hiroshima}
T.~Hiroshima,
\emph{Majorization criterion for distillability of a bipartite quantum state},
Phys. Rev. Lett. \textbf{91} (2003), no.~5, 057902.

\bibitem{HornJohnson}
R.~A. Horn and C.~R. Johnson,
\emph{Matrix Analysis},
2nd ed., Cambridge University Press, Cambridge, 2013.

\bibitem{Klemes}
I.~Kleme\v{s},
\emph{Symmetric polynomials and $\ell^p$ inequalities for certain intervals
of $p$},
Houston J. Math. \textbf{37} (2011), no.~1, 285--295.

\bibitem{Lin2016}
M.~Lin,
\emph{A treatment of a determinant inequality of Fiedler and Markham},
Czechoslovak Math. J. \textbf{66} (2016), no.~3, 737--742.

\bibitem{LinWolkowicz}
M.~Lin and H.~Wolkowicz,
\emph{An eigenvalue majorization inequality for positive semidefinite block
matrices},
Linear Multilinear Algebra \textbf{60} (2012), no.~11--12, 1365--1368.

\bibitem{Mhanna}
A.~Mhanna,
\emph{On symmetric norm inequalities and positive definite
block-matrices},
Math. Inequal. Appl. \textbf{21} (2018), no.~1, 133--138.

\bibitem{Sababheh}
M.~Sababheh,
\emph{Numerical range geometry and sharp inequalities for positive block
matrices},
Positivity \textbf{31} (2027), article no.~4,
\url{https://doi.org/10.1007/s11117-026-01252-1};
arXiv:2610.04377.

\bibitem{Sra}
S.~Sra,
\emph{Logarithmic inequalities under a symmetric polynomial dominance order},
Proc. Amer. Math. Soc. \textbf{147} (2019), no.~2, 481--486;
arXiv:1509.05902.

\end{thebibliography}
\end{document}